\documentclass[11pt]{article}
\usepackage[margin=1in]{geometry}
\usepackage{amsmath,amssymb,amsthm}
\usepackage{tikz}
\definecolor{ink}{HTML}{193848}
\definecolor{sea}{HTML}{006964}
\definecolor{rust}{HTML}{AA4515}
\usepackage[hidelinks]{hyperref}
\hypersetup{pdftitle={The maximum and typical Stanley--Wilf limits have the same exponent},pdfauthor={Jesse Geneson}}
\newtheorem{theorem}{Theorem}
\newtheorem{lemma}[theorem]{Lemma}
\newcommand{\ex}{\operatorname{ex}}
\newcommand{\E}{\mathbb E}

\title{The maximum and typical Stanley--Wilf limits\\have the same exponent}
\author{Jesse Geneson}
\date{}
\begin{document}
\maketitle
\vspace{-2em}
\begin{abstract}
We prove that the maximum Stanley--Wilf limit for patterns of length $k$ is $\exp(k^{1/2+o(1)})$. For all sufficiently large $k$, we obtain a lower bound of $\exp(\Omega(\sqrt{k}))$ for all but a fraction at most $2^{-k}$ of the patterns. We also show that for each fixed $0<\alpha<1/2$, the number of permutations of length $k$ with Stanley--Wilf limit at most $\exp(k^\alpha)$ is $(k!)^{2\alpha+o(1)}$. The same results hold for the F\"uredi--Hajnal limit. We have formalized the proofs in Lean.
\end{abstract}

\section{Introduction}

Let $\pi$ be a permutation of length $k\ge2$. A permutation \emph{avoids} $\pi$ if it has no subsequence in the same relative order as $\pi$. Let $\operatorname{Av}_n(\pi)$ be the set of permutations of length $n$ avoiding $\pi$. Marcus and Tardos \cite{MT} proved the Stanley--Wilf conjecture that $|\operatorname{Av}_n(\pi)|\le K_\pi^n$ for some constant $K_\pi$ depending only on $\pi$. Arratia \cite[Theorem~1]{Arratia} showed that the sequence $|\operatorname{Av}_n(\pi)|$ is supermultiplicative. Thus by Fekete's lemma the least such constant is the \emph{Stanley--Wilf limit}
\[
 L(\pi)=\lim_{n\to\infty}|\operatorname{Av}_n(\pi)|^{1/n}.
\]

Let $S_k$ be the maximum of $L(\pi)$ over all permutations $\pi$ of length $k$. Thus $S_k$ is the least base we can use in the Stanley--Wilf conjecture if we know only the length of the forbidden pattern. Arratia \cite[Conjecture~1]{Arratia} conjectured that $S_k\le(k-1)^2$. Albert, Elder, Rechnitzer, Westcott and Zabrocki \cite{Albert} disproved this conjecture by showing that $L(4231)\ge9.47$. Fox \cite{Fox} showed that $S_k$ exceeds every polynomial in $k$. His bounds, including the improved lower bound recorded by Cibulka and Kyn\v cl \cite[Section~1]{CK}, give
\[
 \exp(\Omega(\sqrt{k}))\le S_k\le\exp(O(k)).
\]

For almost all permutations $\pi$ of length $k$, results of Fox \cite[Section~1]{CK} and Geneson \cite{G} give $\log L(\pi)=k^{1/2+o(1)}$. How much larger can $\log S_k$ be? The upper bound above still allows an exceptional pattern to have $\log L(\pi)$ of order $k$. We show that $\log S_k=k^{1/2+o(1)}$ too. Thus the exponent of $k$ in the logarithm of the limit is the same for the maximum and for almost all patterns.

We prove this by bounding the number of ones in a zero-one matrix. Let $P$ be the permutation matrix with ones at $(i,\pi(i))$ for $i\in[k]=\{1,\ldots,k\}$. We say that a zero-one matrix $A$ \emph{contains} $P$ if we can obtain $P$ by selecting $k$ rows and $k$ columns of $A$ in order and changing some ones to zeros. Otherwise $A$ \emph{avoids} $P$. In a permutation matrix the chosen rows specify the positions of a subsequence and the chosen columns give its values in increasing order. Thus the matrix avoids $P$ exactly when the permutation avoids $\pi$. We write $L(P)=L(\pi)$.

Let $\ex(n,P)$ be the maximum number of ones in an $n\times n$ zero-one matrix avoiding $P$. Marcus and Tardos \cite{MT} answered a question of F\"uredi and Hajnal \cite[Section~9]{FH} by proving that $\ex(n,P)=O(n)$ for each $P$. Klazar \cite{Klazar} had shown that this implies the Stanley--Wilf conjecture.

Since $\ex(n,P)$ is superadditive by a result of Pach and Tardos \cite[Lemma~1(ii)]{PT}, the \emph{F\"uredi--Hajnal limit} $c(P)=\lim_{n\to\infty}\ex(n,P)/n$ is the least $c$ such that $\ex(n,P)\le cn$ for all $n$.

The two limits are polynomially related. Cibulka \cite{C} proved that
\begin{equation}\label{comparison}
 L(P)\le 2.88c(P)^2 \qquad\text{and}\qquad c(P)=O\bigl(L(P)^{9/2}\bigr).
\end{equation}
Taking logarithms gives $\log L(P)\le 2\log c(P)+O(1)$ and $\log c(P)\le(9/2)\log L(P)+O(1)$. Thus if one logarithm is $k^{1/2+o(1)}$, so is the other. All logarithms are natural unless otherwise indicated.

Let $C_k$ be the maximum of $c(P)$ over all permutation matrices of order $k$. The proof of Marcus and Tardos \cite{MT} gives $C_k\le\exp(O(k\log k))$. Fox \cite[Theorem~13]{Fox} proved that $C_k\le3k\,2^{8k}$, and Cibulka and Kyn\v cl \cite[Corollary~1.7]{CK} improved this to $C_k\le(8/3)(k+1)^2 2^{4k}$. We obtain the following subexponential bound.

\begin{theorem}\label{main}
There is an absolute constant $K>0$ such that for every permutation matrix $P$ of sufficiently large order $k$,
\[
 \max\{c(P),L(P)\}\le \exp\bigl(\sqrt{k}\exp(K\sqrt{\log k})\bigr).
\]
\end{theorem}

Since $\exp(K\sqrt{\log k})=k^{K/\sqrt{\log k}}=k^{o(1)}$, Theorem~\ref{main} and Fox's lower bound give
\[
 \log S_k=k^{1/2+o(1)}\qquad\text{and}\qquad\log C_k=k^{1/2+o(1)}.
\]

Let $P_k$ be a uniformly random permutation matrix of order $k$. Fox proved that $\log c(P_k)=\Omega(\sqrt{k/\log k})$ with probability tending to one \cite[Section~1]{CK}. Cibulka and Kyn\v cl \cite[Corollary~1.2]{CK} proved an upper bound of $O(k^{2/3}(\log k)^{7/3}/(\log\log k)^{1/3})$ with probability tending to one, and Geneson \cite[Theorem~1]{G} improved this to $O(\sqrt{k}(\log k)^{5/2})$. These bounds explain the exponent $1/2$ for almost all patterns, since powers of $\log k$ are $k^{o(1)}$. The last upper bound is smaller than our bound for the maximum.

We remove the factor of $\sqrt{\log k}$ from the denominator in the lower bound by counting the exceptions. More generally, we estimate the number of permutations with a given upper bound on either limit.

\begin{theorem}\label{count}
There is an absolute constant $B>0$ such that for every $k\ge 2$ and $t\ge 1$, at most $(Bt^2)^k$ permutation matrices $P$ of order $k$ satisfy
\[
 \min\{\log c(P),\log L(P)\}\le t.
\]
For each fixed $0<\alpha<1/2$, the number satisfying $\max\{\log c(P),\log L(P)\}\le k^\alpha$ is $(k!)^{2\alpha+o(1)}$.
\end{theorem}

The two assertions give the count for either limit separately. Indeed, requiring both logarithms to be at most $k^\alpha$ gives a lower bound on either count. Requiring at least one to be at most $k^\alpha$ gives an upper bound of $(Bk^{2\alpha})^k=(k!)^{2\alpha+o(1)}$ by Stirling's formula.

Fix $a>0$ small enough that $Bea^2\le1/2$. For all sufficiently large $k$ we have $a\sqrt{k}\ge1$, so taking $t=a\sqrt{k}$ in Theorem~\ref{count} and using $k!\ge(k/e)^k$ gives
\[
 \Pr\bigl(\min\{\log c(P_k),\log L(P_k)\}\le a\sqrt{k}\bigr)\le \frac{(Ba^2k)^k}{k!}\le (Bea^2)^k\le 2^{-k}.
\]
Thus outside a fraction at most $2^{-k}$ of the patterns both logarithms exceed $a\sqrt{k}$. Dividing the bound $\sqrt{k}\exp(K\sqrt{\log k})$ in Theorem~\ref{main} by $a\sqrt k$ shows that each logarithm is within a factor of $\exp(O(\sqrt{\log k}))$ of its maximum.

Both proofs use partitions of the rows and columns of $P$ into consecutive intervals. Call the ones of $P$ its \emph{points} and a cell of the partition \emph{occupied} if it contains a point. With $r$ intervals on each axis, at most $\min\{r^2,k\}$ cells are occupied since there are $r^2$ cells and $k$ points. Dividing by the number of row intervals gives an average of at most $\min\{r,k/r\}$ occupied cells per row interval. The two bounds agree at $r=\sqrt{k}$.

We show in Section~\ref{lower} that if this average is large, then both limits are large. For the upper bound we have to account for cells with many points. In Sections~\ref{choices}--\ref{end} we prove Theorem~\ref{main} by weighting the square root of each cell count according to the density of zeros in a corresponding rectangle of a second matrix. We control the sum of these weights in every row and column of cells. In Section~\ref{blocks} we use both bounds to count the permutations with small limits. In Section~\ref{scatter} we apply our results to a family of permutations fixing all odd positions.

\section{Occupied cells}\label{lower}

Partition the rows of $P$ into $r$ consecutive nonempty intervals and the columns into $s$ consecutive nonempty intervals. This gives an $r\times s$ grid. A row of the grid consists of the $s$ cells $R\times C$ with the same row interval $R$. Similarly a column of the grid consists of the $r$ cells with the same column interval $C$. Let $t_{RC}$ be the number of points in $R\times C$ and let $z$ be the number of occupied cells.

Count the occupied cells in each of the $r$ rows of the grid and in each of its $s$ columns. The row counts sum to $z$ and the column counts sum to $z$, so the average of all $r+s$ counts is $2z/(r+s)$. Now give each cell weight $\sqrt{t_{RC}}$. Each weight occurs in one row sum and one column sum, so the mean of these $r+s$ sums is the second quantity in
\begin{equation}\label{scale}
 \frac{2z}{r+s}\le\frac{2\sum_{R,C}\sqrt{t_{RC}}}{r+s}\le\frac{2\sqrt{rsk}}{r+s}\le\sqrt{k}.
\end{equation}
The first inequality holds since each occupied cell has weight at least one. The second follows from Cauchy--Schwarz and $\sum_{R,C}t_{RC}=k$, and the third follows from $2\sqrt{rs}\le r+s$. Equality throughout requires that each occupied cell have just one point, all the counts $t_{RC}$ be equal and $r=s$. Thus equality holds exactly when the grid is square and every cell has one point.

For the lower bound we use
\[
 d(P)=\max\frac{z}{r+s},
\]
where the maximum is over all interval partitions of the two axes. Thus $2d(P)$ is the largest possible average of the occupied cell counts. For the upper bound we will need to control \emph{each} row and column sum of the square roots. If $j$ divides $k$ and we divide each axis into $j$ equal intervals, then for each row interval $R$ we have
\[
 \left(\sum_C\sqrt{t_{RC}}\right)^2\le j\sum_C t_{RC}=j|R|=k,
\]
since $P$ has one point in each of its rows. The same bound holds for each column interval.

Suppose $k=m^2$. Then $d(P)=m/2$ exactly when the partition into intervals of length $m$ on both axes gives one point in each cell. Indeed, equality in \eqref{scale} forces $r=s=m$, and the $m$ points in each grid row or column force its interval to have length $m$. One example is the \emph{grid permutation} $G_m$ of Fox \cite[Lemma~4]{Fox}, which sends $im+j+1$ to $jm+i+1$ for $0\le i,j<m$. Another, when $m=2^a$, sends $i$ to one plus the number obtained by reversing the $2a$ bits of $i-1$, including leading zeros. The first $a$ bits of $i-1$ specify its grid row. The first $a$ bits after reversal specify the grid column. Together these two strings determine $i$.

In each grid row we can assign its $m$ cells bijectively to the $m$ rows of $P$ in the corresponding interval. Independently, in each grid column we can do the same for the columns of $P$. These choices determine the two coordinates of the point in every cell and can be recovered from $P$. Thus for a uniformly random permutation the probability of occupying every cell is $(m!)^{2m}/(m^2)!=\exp(-k+o(k))$ by Stirling's formula.

Fox proved that $\log c(G_m)=\Omega(m)$ \cite[Section~1]{CK}. We will get a lower bound of the same order even if only a fixed positive fraction of the $m^2$ cells are occupied. We use the dyadic construction of Fox \cite[Theorem~6]{Fox} and the counting argument of Geneson and Tian \cite[Lemma~4.9 of the arXiv version]{GT}, who credit a lecture of Fox. Their argument uses a partition in which every cell is occupied. For our argument it suffices that each grid row and column have many occupied cells.

\begin{lemma}\label{lowerd}
For every permutation matrix $P$ of order at least two, $d(P)=O(1+\log c(P))$.
\end{lemma}

\begin{proof}
Fix a positive integer $h$ and suppose $d(P)>2048h$. We will show that $c(P)\ge 2^{5h}$. Put $N=2^{6h}$. It suffices to find an $N\times N$ matrix avoiding $P$ with at least $N^2/2^h$ ones, since then $c(P)\ge\ex(N,P)/N\ge N/2^h=2^{5h}$.

By the definition of $d(P)$, we can choose a grid with $r$ row intervals, $s$ column intervals and $z$ occupied cells such that
\[
 \frac{z}{r+s}=d(P)>2048h.
\]
Thus $z>2048h(r+s)$. Repeatedly delete any grid row or column with fewer than $2048h$ occupied cells. Since there are at most $r+s$ deletions, we cannot delete all $z$ occupied cells. Each remaining grid row has occupied cells in at least $2048h$ remaining columns, and conversely. Fix this set of occupied cells.

We construct a random $N\times N$ matrix $A$. Starting with $[N]$, divide each interval into two equal consecutive intervals until we reach singletons. Call all these intervals, including $[N]$, \emph{dyadic}. Keep each product of two dyadic intervals independently with probability $p$ given by $p^{64h}=3/4$. Put a one in each position of $A$ for which all the dyadic rectangles containing it are kept, and put zeros elsewhere.

Each index belongs to one dyadic interval at each of $6h+1$ levels. Thus a given position belongs to $(6h+1)^2$ dyadic rectangles, one for each pair of levels. Since $6h+1\le8h$, the expected fraction of ones is
\[
 p^{(6h+1)^2}\ge p^{64h^2}=(3/4)^h.
\]

We will show that the probability that $A$ contains $P$ is at most $(1/4)^h$. A copy of $P$ forces many rectangles to be kept. To count the possibilities for these rectangles we need only record two trees.

Suppose we have a copy of $P$ in $A$. For each remaining grid row, group the rows of $A$ selected for its row interval in $P$. Each group has at least $2048h$ rows since its grid row has at least $2048h$ occupied cells and no two points of $P$ share a row.

For each group start with $[N]$ and pass to a half as long as it contains the whole group. Each step halves the length, and a singleton cannot contain the group. Mark the interval where we stop. The first and last rows of the group are now in opposite halves, so the midpoint of the mark lies between their indices. Since the groups are disjoint and in order, the midpoints give their order and the marks are distinct.

To illustrate the rule, take the smaller groups $\{2,3\},\{4,5\},\{6,7\}$ with marks $[1,4],[1,8],[5,8]$, where $[a,b]$ denotes the integers from $a$ to $b$. For $\{4,5\}$ we stop at $[1,8]$ since $4$ lies in $[1,4]$ and $5$ in $[5,8]$. This mark contains the other two, but the midpoints $5/2,9/2,13/2$ give the correct order.

Form a tree whose nodes are the marked row intervals and all the dyadic intervals containing at least one of them. The root is $[N]$. The children of an interval are those of its two halves that belong to the tree. Record which nodes are marked. Group the selected columns in the same way and form the column tree.

Fix the two marked trees. Match the remaining grid rows in order to the row marks in increasing order of midpoint, and do the same for columns. Write $U_R$ and $V_C$ for the marks assigned to grid row $R$ and grid column $C$. For a remaining occupied cell $R\times C$, consider a point of $P$ in this cell. In any copy giving these trees, the corresponding one of $A$ lies in $U_R\times V_C$, since its row and column belong to the two groups. Thus we must have kept every dyadic rectangle
\[
 I\times J\qquad\text{with}\qquad I\supseteq U_R,\quad J\supseteq V_C.
\]
We can list these rectangles for every remaining occupied cell using just the two marked trees, without specifying the copy.

Suppose the row and column trees have $x$ and $y$ nodes, respectively. Each interval $I$ in the row tree contains some mark $U_R$. There are at least $2048h$ remaining columns $C$ for which $R\times C$ is occupied. For each of them $I\times V_C$ is one of the required rectangles. These rectangles are distinct since the column marks are distinct. Different choices of $I$ give different row intervals, so we have at least $2048hx$ required rectangles.

Interchanging rows and columns gives at least $2048hy$. The two counts may overlap, so we take the larger of them. Thus with $w=x+y$ we need at least
\[
 2048h\max\{x,y\}\ge1024hw
\]
distinct rectangles. By independence and since $(3/4)^4<1/2$, the probability that all these rectangles are kept is at most
\[
 p^{1024hw}=(3/4)^{16w}\le 2^{-4w}.
\]

There are at most $2^{3w}$ pairs of marked trees with $w$ nodes in all. Read the row tree first and then the column tree. In each tree visit the root, then the left subtree and then the right subtree, using the same rule recursively. At each node record three bits telling whether it is marked and whether each of its two children is present. Since the root is $[N]$ and its successive left and right halves are fixed, these bits recover the intervals themselves. The child bits also tell us when we have finished the first tree.

Each remaining grid row has occupied cells in at least $2048h$ columns, so the column tree alone has at least $2048h$ marks. Thus $w\ge2048h\ge2h+1$. Every copy gives a pair of marked trees, and for any fixed pair the probability that all its required rectangles are kept is at most $2^{-4w}$. Thus by the union bound
\[
 \Pr(A\text{ contains }P)\le\sum_{w\ge2h+1}2^{3w}2^{-4w}
 =\sum_{w\ge2h+1}2^{-w}=4^{-h}.
\]

Let $X$ be the number of ones in $A$. Our estimate for the expected fraction of ones gives $\E X\ge N^2(3/4)^h$. If $A$ avoids $P$, then $X\le\ex(N,P)$. Otherwise $X\le N^2$. Weighting these two bounds by the probabilities of the two cases, with $q=\Pr(A\text{ contains }P)\le4^{-h}$, gives
\[
 N^2(3/4)^h\le\E X\le (1-q)\ex(N,P)+qN^2
 \le\ex(N,P)+N^2(1/4)^h.
\]
The first and last terms of the expansion of $(1/2+1/4)^h$ give $(3/4)^h\ge(1/2)^h+(1/4)^h$. Subtracting $N^2(1/4)^h$ now gives $\ex(N,P)\ge N^2/2^h$.

We have proved that $d(P)>2048h$ implies $c(P)\ge2^{5h}$. Now take $h=\lfloor(\log_2 c(P))/5\rfloor+1$. Since $c(P)\ge\ex(1,P)=1$, this is a positive integer. We have $2^{5h}>c(P)$, so $d(P)\le2048h=O(1+\log c(P))$.
\end{proof}

By Lemma~\ref{lowerd}, $\log c(P)=\Omega(d(P))$ as $d(P)\to\infty$. Since \eqref{comparison} gives $\log c(P)\le(9/2)\log L(P)+O(1)$, we get the same lower bound for $\log L(P)$. For example, put $m=\lfloor\sqrt{k}\rfloor$ and fix $\delta>0$. If some $m\times m$ grid has at least $\delta k$ occupied cells, then $d(P)\ge\delta k/(2m)\ge\delta\sqrt{k}/2$, so both logarithms are $\Omega(\sqrt{k})$.

For comparison, an earlier upper bound uses the largest number of points in a cell. Divide each axis into intervals of length $s$ except possibly the last and put $t_s(P)=\max_{R,C}t_{RC}$ for this grid. Geneson \cite[Theorem~3]{G} proved that
\[
 \log c(P)=O\left(\frac{k\,t_s(P)}s(\log k)^2\right)
 \qquad (1\le s\le\lfloor k/2\rfloor+1).
\]
For $s=\lceil\sqrt{k\log k}\rceil$ we have $k/s\le\sqrt{k/\log k}$ and $t_s(P_k)=O(\log k)$ with probability tending to one \cite[Section~3]{G}. Thus $\log c(P)=O(\sqrt{k}(\log k)^{5/2})$ for almost all permutations.

Now suppose $k=m^2$ and $d(P)=m/2$. Then both logarithms are $\Omega(m)$ by the lower bound above. By the equality case of \eqref{scale}, each cell of the grid with $s=m$ has one point. Thus $t_m(P)=1$, so $\log c(P)=O(m(\log m)^2)$, as Cibulka and Kyn\v cl \cite[Theorem~1.3]{CK} proved for $G_m$. The same upper bound holds for $\log L(P)$ by \eqref{comparison}.

Even one cell with many points can make this estimate weak. Suppose $k=2n$ with $n\ge3$ and $\pi$ fixes every odd position. The cell in the first $s$ rows and first $s$ columns contains at least $\lceil s/2\rceil$ diagonal points. No cell has more than $s$ points, so $1/2\le t_s(P)/s\le1$ for every allowed $s$. Thus the estimate gives only $O(k(\log k)^2)$.

For example, take $n=m^2$ and $\pi(2i)=2G_m(i)$ for $1\le i\le n$. Divide both axes into intervals of length $2m$. The $m$ even indices in each interval correspond to an interval of length $m$ for $G_m$, so every cell has one point from the even positions. Thus $d(P)\ge m^2/(2m)=m/2$. The odd positions add $m$ points to each diagonal cell. Each grid row and column now has one cell with $m+1$ points and $m-1$ cells with one point each. Thus each row and column sum of $(\sqrt{t_{RC}})$ is $m-1+\sqrt{m+1}$. We will use such sums in the proof of the upper bound.

\section{Choosing intervals in the host matrix}\label{choices}

To bound $c(P)$ it suffices to find $P$ in sufficiently dense matrices of a single order $u$. Indeed, Cibulka and Kyn\v cl \cite[Theorem~1.5]{CK} proved that if $u$ is a positive integer, $1/u<q<1$ and $\ex(u,P)<qu^2$, then
\begin{equation}\label{transfer}
 c(P)\le 2u^{3+\lceil\log u/(-\log q)\rceil}.
\end{equation}
Fix $0<\eta<1-1/u$. Suppose every $u\times u$ zero-one matrix with at most $\eta u^2$ zeros contains $P$. Then every avoiding matrix of this order has more than $\eta u^2$ zeros, so $\ex(u,P)<(1-\eta)u^2$. Taking $q=1-\eta$ in \eqref{transfer} and using $-\log(1-\eta)\ge\eta$ and $\lceil x\rceil\le x+1$ gives
\[
 \log c(P)\le\log 2+\left(4+\frac{\log u}{\eta}\right)\log u
 =O\left(\frac{(\log u)^2}{\eta}\right).
\]
Thus for Theorem~\ref{main} it suffices to prove this containment with $\log u=\exp(O(\sqrt{\log k}))$ and $1/\eta=\sqrt{k}\exp(O(\sqrt{\log k}))$, since $\log L(P)\le\log 2.88+2\log c(P)$ by \eqref{comparison}.

Fix a $u\times u$ zero-one matrix with at most $\eta u^2$ zeros, which we call the \emph{host}. We want to assign the $k$ rows of $P$ disjoint nonempty intervals of host rows in order, and similarly for columns. For each point of $P$ we then need a one in the rectangle given by its two assigned intervals. These ones give a copy of $P$ since no two points share a row or column.

We start with one row interval and one column interval of $P$ and assign them all the rows and all the columns of the host, respectively. Whenever we cut a row interval $R$ of $P$, we assign its parts disjoint subintervals of its host interval $I_R$ in order. We do the same for column intervals $C$ and their host intervals $J_C$.

For a nonempty host rectangle $Q$, let $p(Q)$ be $\eta$ plus the fraction of zeros in $Q$. We add $\eta$ so that $\log p(Q)\ge\log\eta$ even if $Q$ has no zeros. We multiply the weight $\sqrt{t_{RC}}$ from Section~\ref{lower} by $p$ on the corresponding host rectangle, giving
\[
 W_{RC}=\sqrt{t_{RC}}\,p(I_R\times J_C).
\]
Initially the only cell has $k$ points and the fraction of zeros in the host is at most $\eta$, so its weight is at most $2\eta\sqrt k$. Our goal is to cut down to singletons keeping every row and column sum of $W$ below one. Indeed, since the weights are nonnegative, each weight is at most its row sum. Once all intervals of $P$ are singletons, each occupied cell has just one point, so its weight is $p(I_R\times J_C)$. If this is less than one, the rectangle contains a one since a rectangle of zeros has $p=1+\eta$.

To see why we use square roots, fix an integer $b\ge2$. Suppose a cell with $t>0$ points splits into a $b\times b$ grid with $t/b^2$ points per cell and the same value of $p$ as before. The contribution to each new row or column is $b\sqrt{t/b^2}\,p=\sqrt{t}\,p$. With $t^\gamma$ in place of $\sqrt t$, the contribution would change by a factor of $b^{1-2\gamma}$. This grows with $b$ for $\gamma<1/2$, while $\gamma>1/2$ gives a larger initial weight.

In Section~\ref{cuts} we cut each interval $S$ of $P$ into at most $b$ parts, each a singleton or of size at most $4|S|/b$. We will show that the bound on the row and column sums increases by at most a constant factor independent of $b$. Thus by taking $b$ large we can reduce the sizes of the parts much faster than the bound on the sums increases.

We first choose a subinterval of each host interval and divide it into $b$ equal parts. Since we have yet to cut $P$, we want to bound $p$ on all $b^2$ resulting rectangles for each old cell. If we simply divide the old rectangle into $b^2$ equal rectangles, all its zeros might lie in one of them, multiplying the fraction of zeros there by $b^2$. We avoid this factor in expectation by choosing the depth of subdivision at random.

\begin{lemma}\label{windows}
Let $0<\eta<1$, let $b\ge2$ be an integer and put $T=\lceil 2b^2\log(2/\eta)\rceil$. Suppose both side lengths of a nonempty host rectangle $Q_0$ are divisible by $b^T$. On each axis start with the whole interval at depth zero and divide every interval at depth less than $T$ into $b$ equal consecutive \emph{children} at the next depth.

Independently on each axis choose a depth uniformly from $0,\ldots,T-1$ and then an interval uniformly at this depth. Let $Q$ be the product of the two chosen intervals. Call the $b^2$ products of their children the children of $Q$. If $h$ is the maximum of $p$ on these children, then $\E h\le3p(Q_0)$.
\end{lemma}

\begin{proof}
Put $p_0=p(Q_0)$ and $f=p(Q)$. Let $g_1,\ldots,g_{b^2}$ be the values of $p$ on the children of $Q$. Their average is $f$ since the children partition $Q$ into equal areas. We will bound the largest of the $g_i$ in terms of the increase in the average of $\phi(x)=x\log x$ when we pass from $Q$ to its children. We can then bound the expected increase by summing over the depths.

Put
\[
 \Delta=\frac1{b^2}\sum_{i=1}^{b^2}\phi(g_i)-\phi(f).
\]
Since $\phi''(x)=1/x>0$ for $x>0$, the graph of $\phi$ lies above its tangent line at any $a>0$, given by
\[
 \ell_a(x)=\phi(a)+\phi'(a)(x-a)=(1+\log a)x-a.
\]
Since the $g_i$ have mean $f$, the values $(1+\log f)g_i-f$ have mean $(1+\log f)f-f=\phi(f)$. Thus
\[
 b^2\Delta=\sum_i\bigl(\phi(g_i)-\ell_f(g_i)\bigr).
\]
All the summands are nonnegative, so we can keep just one with $g_i=h$. To bound $\phi(h)$ from below we use the tangent at $ef$. We chose $ef$ because $\log(ef)=1+\log f$, so the slope of $\ell_{ef}$ exceeds that of $\ell_f$ by one. Since $e<3$, we get
\[
 b^2\Delta\ge\phi(h)-\ell_f(h)\ge\ell_{ef}(h)-\ell_f(h)
 =h-(e-1)f\ge h-2f.
\]
Thus $h\le2f+b^2\Delta$. To prove the lemma it now suffices to show that $\E f=p_0$ and $b^2\E\Delta\le p_0$.

For $0\le i,j\le T$, let $F(i,j)$ be the average of $\phi(p)$ over the $b^{i+j}$ rectangles at row depth $i$ and column depth $j$. These rectangles partition $Q_0$ into equal areas, so the average of $p$ is $p_0$ at every pair of depths. In particular $\E f=p_0$. By Jensen's inequality $F(i,j)$ is at least $\phi(p_0)$. Also $p\le1+\eta<2$, so averaging $p\log p\le p\log2$ gives
\[
 p_0\log p_0\le F(i,j)\le p_0\log 2.
\]

Fix the two chosen depths $i,j<T$. Each rectangle at these depths is equally likely to be $Q$. Averaging first over its $b^2$ children and then over $Q$ gives equal weight to every rectangle at depths $i+1,j+1$, since each has exactly one parent at depths $i,j$. Thus the mean of $\Delta$ for these depths is $F(i+1,j+1)-F(i,j)$. Averaging over the $T^2$ equally likely pairs of depths gives
\[
 T^2\E\Delta=\sum_{i,j=0}^{T-1}\bigl(F(i+1,j+1)-F(i,j)\bigr).
\]
Each $F(i,j)$ with $1\le i,j<T$ occurs once with each sign and cancels. There remain $T^2-(T-1)^2=2T-1$ terms of each sign. Pairing each term we add with one we subtract gives differences of at most $p_0\log 2-p_0\log p_0$. Thus
\[
 T^2\E\Delta\le(2T-1)p_0\log(2/p_0).
\]
Since $p_0\ge\eta$ and we chose $T\ge2b^2\log(2/\eta)$, we have
\[
 b^2\E\Delta\le \frac{2b^2\log(2/p_0)}{T}p_0
 \le\frac{2b^2\log(2/\eta)}{T}p_0\le p_0.
\]
It follows that $\E h\le2\E f+b^2\E\Delta\le 3p_0$.
\end{proof}

For one cell Lemma~\ref{windows} bounds the expected maximum over the children. We need to use the same host row interval for every cell in a grid row, and similarly for columns. The next lemma will let us make these choices one axis at a time.

\begin{lemma}\label{select}
Suppose each row of a finite array is chosen from a finite list of nonnegative row vectors with specified probabilities. If every row sum and every column sum has expectation at most $B>0$, we can choose one vector of positive probability from each list so that all row and column sums are at most $6B$.
\end{lemma}

\begin{proof}
We first bound the row sums. In each list retain only the vectors of positive probability whose entries sum to at most $2B$. By Markov's inequality the retained vectors have total probability at least $1/2$ in each list. Divide each retained probability by this total in its list. Since the entries are nonnegative and no probability more than doubles, each expected entry is at most twice its original value. Thus each expected column sum is now at most $2B$.

To bound all the column sums at once, we use the multicolour extension of the Beck--Fiala theorem \cite{BF} due to Doerr and Srivastav \cite{DS}. Suppose we have $r$ lists of $c\ge2$ vectors in $\mathbb R^s$. Let $v_{ia}$ be vector $a$ in list $i$ and $p_{ia}$ its probability. Write $\bar v_i=\sum_{a=1}^c p_{ia}v_{ia}$. For rational entries and probabilities, the theorem as stated by Gla{\ss}er, Reitwie{\ss}ner and Witek \cite[Theorem~2]{GRW} gives
\[
 \min_{a_1,\ldots,a_r\in[c]}
 \left\|\sum_{i=1}^r v_{i a_i}-\sum_{i=1}^r\bar v_i\right\|_\infty
 \le 2\max_{i,a}\|v_{ia}\|_1.
\]
Here $\|v\|_\infty$ is the largest absolute value of an entry and $\|v\|_1$ is the sum of the absolute values. In the matrix of the cited theorem the vectors in list $i$ form the columns of block $i$. Choosing one column per block gives the indices $a_i$, and the entries of the difference on the left are the errors in the $s$ coordinate sums.

The inequality also holds for real entries and probabilities. For each fixed choice of indices the error on the left is continuous in the entries and probabilities. The minimum of these finitely many continuous functions is continuous, as is the right side. To approximate each distribution, choose positive rational approximations to its probabilities and divide them by their sum. This sum tends to one, so the normalized probabilities converge to the original probabilities. Approximate the vector entries by rationals as well and pass to the limit in the displayed inequality.

Now take $c$ to be the larger of two and the maximum length of a retained list. In each shorter list repeat one vector until the list has length $c$, dividing its probability equally among its copies. This preserves the mean of each list, and every copy represents an original choice of positive probability.

Apply the inequality with one list per row. Coordinate $j$ of $\sum_i\bar v_i$ is the expected sum in column $j$, which is at most $2B$. Each listed vector has $\ell_1$ norm at most $2B$ by our restriction on row sums. Thus we can choose the rows so that every column sum is at most $2B+2(2B)=6B$. Every row sum is at most $2B$ by construction.
\end{proof}

\section{Cutting the pattern}\label{cuts}

Recall that a cell $R\times C$ of $P$ has weight $W_{RC}=\sqrt{t_{RC}}\,p(I_R\times J_C)$. We first choose $b$ subintervals of each host interval. We then use the distribution of zeros in the resulting rectangles to decide where to cut $P$.

\begin{lemma}\label{step}
Let $b\ge2$ be an integer and let $T$ be as in Lemma~\ref{windows}. Suppose all host interval lengths are divisible by $b^T$ and each row and column sum of $W$ is at most $A>0$. We can cut each row and column interval $S$ of $P$ into at most $b$ consecutive parts and assign the parts disjoint subintervals of its host interval in order so that
\begin{enumerate}
\item each nonsingleton part of $S$ has size at most $4|S|/b$,
\item for some $1\le j\le T$ depending on $S$, each new host interval for $S$ has length equal to the old length divided by $b^j$,
\item each row and column sum of the new weight array $W'$ is at most $216A$.
\end{enumerate}
\end{lemma}

\begin{figure}[!ht]
\centering
\begin{tikzpicture}[x=1pt,y=-1pt,every node/.style={font=\small,text=ink},line join=round]
\foreach \i/\a/\b/\u/\v/\tone in {
 1/0/18/0/9/sea,2/18/36/9/14/sea,3/36/54/14/19/rust,4/54/72/19/28/rust,
 5/72/90/28/37/sea,6/90/108/37/42/sea,7/108/126/42/47/sea,8/126/144/47/56/sea}{
 \fill[\tone!9] (137,\a) -- (170,2.25*\u) -- (170,2.25*\v) -- (137,\b) -- cycle;
 \draw[\tone!55,line width=.45pt] (137,\a) -- (170,2.25*\u);
 \filldraw[fill=\tone!17,draw=\tone!65,line width=.45pt] (170,2.25*\u) rectangle (195,2.25*\v);
 \node at (182.5,{1.125*(\u+\v)}) {$\i$};
 \draw[\tone,line width=.85pt] (192,{1.125*(\u+\v)}) -- (215,{1.125*(\u+\v)});
 \fill[\tone] (195,{1.125*(\u+\v)}) circle (1.5pt);
}
\draw[sea!55,line width=.45pt] (137,144) -- (170,126);
\draw[ink!40,dashed] (170,126) -- (170,144) -- (195,144) -- (195,126);
\fill[rust!12] (9,36) rectangle (137,72);
\foreach \i in {1,...,7}{
 \draw[ink!22,line width=.4pt] (9+16*\i,0) -- (9+16*\i,144);
 \draw[ink!22,line width=.4pt] (9,18*\i) -- (137,18*\i);
}
\draw[ink,line width=.7pt] (9,0) rectangle (137,144) (73,0) -- (73,144);
\foreach \i/\j/\tone in {1/3/sea,2/8/sea,3/6/rust,4/1/rust,5/4/sea,6/7/sea,7/5/sea,8/2/sea}{
 \fill[\tone] (1+16*\j,-9+18*\i) circle (3.1pt);
 \node[anchor=east,inner sep=0pt] at (5,-9+18*\i) {$\i$};
}
\foreach \y in {36,72} \draw[rust,line width=.85pt] (9,\y) -- (137,\y);
\node at (41,-20) {$C_1$};
\node at (105,-20) {$C_2$};
\node at (1.5,-7) {$R$};
\foreach \j in {1,...,7} \draw[ink!58,line width=.4pt] (209,18*\j) -- (215,18*\j);
\node at (205,0) {$0$};
\node at (205,144) {$2$};
\node at (182.5,-8) {Segments};
\node at (224,-8) {$X_R$};
\foreach \i/\x in {1/239.5,2/265.5,3/291.5,4/304.5,5/356.5,6/369.5,7/382.5,8/395.5}{
 \node at (1+16*\i,-7) {$\i$};
 \node at (\x,-7) {$\i$};
}
\fill[rust!13] (215,36) rectangle (454,54);
\foreach \i in {4,8} \fill[ink!7] (215,18*\i-18) rectangle (454,18*\i);
\foreach \i in {1,...,8}{
 \node at (224,18*\i-9) {$\i$};
 \draw[ink!58,line width=.45pt] (215,18*\i) -- (233,18*\i);
}
\draw[ink!58,line width=.5pt] (215,0) rectangle (233,144);
\foreach \x/\j in {233/1,350/2}{
 \foreach \i in {1,...,7}{
   \draw[ink!28,line width=.4pt] (\x+13*\i,0) -- (\x+13*\i,144);
   \draw[ink!28,line width=.4pt] (\x,18*\i) -- (\x+104,18*\i);
 }
 \draw[ink,line width=.7pt] (\x,0) rectangle (\x+104,144);
 \node at (\x+52,-20) {$Y_{C_\j}$};
}
\foreach \x/\i/\j/\tone in {233/1/5/sea,350/2/4/sea,350/3/2/rust,233/3/1/rust,233/5/6/sea,350/5/3/sea,350/6/1/sea,233/7/3/sea}
 \fill[\tone] (\x+13*\j-13,18*\i-18) rectangle (\x+13*\j,18*\i);
\foreach \y in {36,54} \draw[rust,line width=.85pt] (215,\y) -- (454,\y);
\node at (73,157) {Pattern $P$};
\node at (334.5,157) {Child rectangles in the host};
\end{tikzpicture}
\caption{The midpoint rule for $b=8$ with point masses $5M/32$ in $C_1$ and $M/32$ in $C_2$. Dots mark row segment midpoints. The numbers above the grids identify the columns of $P$. Solid blocks are the host rectangles assigned to the points.}\label{map}
\end{figure}
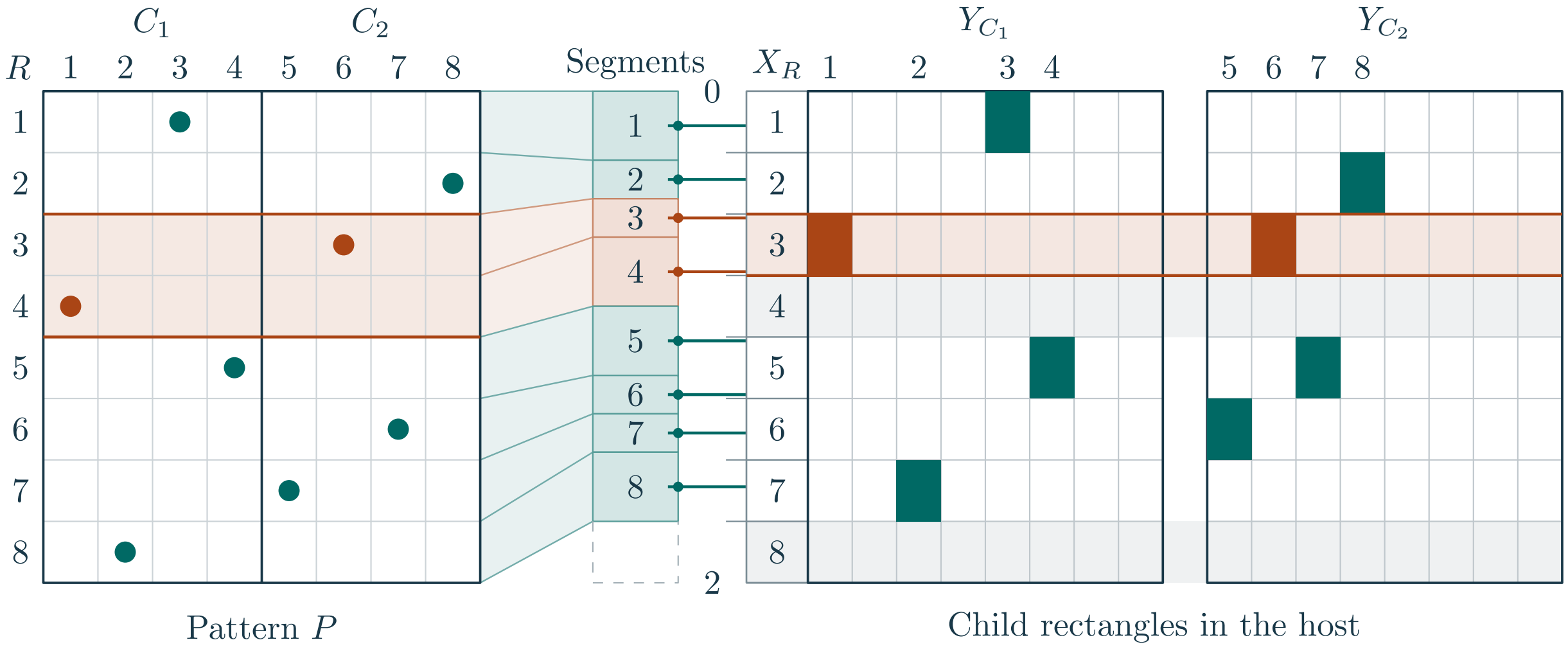

\begin{proof}
For each $R$ choose a subinterval $X_R$ of $I_R$ at random as in Lemma~\ref{windows}, and similarly choose $Y_C$ in $J_C$ for each $C$. Make all these choices independently. We will assign the parts of $R$ to distinct children of $X_R$ in order, and similarly for $C$. If we choose $X_R$ at depth $i$, each child has length $|I_R|/b^{i+1}$. Since $0\le i<T$, this gives the second assertion on both axes.

Let $h_{RC}$ be the maximum of $p$ on the $b^2$ children of $X_R\times Y_C$, and put $H_{RC}=\sqrt{t_{RC}}\,h_{RC}$. By Lemma~\ref{windows}, $\E H_{RC}\le3W_{RC}$, so each row and column sum of $\E H$ is at most $3A$.

We need a single choice of $X_R$ for the whole row $R$. For each possible choice of $X_R$, form the row vector whose entry in column $C$ is the average of $H_{RC}$ over the choices of $Y_C$. Denote this entry by $\overline H_{RC}$. Averaging the vector over $X_R$ gives row $R$ of $\E H$. Thus by Lemma~\ref{select} with $B=3A$ we can fix all the $X_R$ so that each row and column sum of $\overline H$ is at most $6\cdot3A=18A$.

Now the whole column $C$ of $H$ depends only on $Y_C$. Its expectation is column $C$ of $\overline H$ since we averaged over $Y_C$ with the $X_R$ fixed. Applying Lemma~\ref{select} to the transpose with $B=18A$, we can fix all the $Y_C$ so that each row and column sum of $H$ is at most $M=6\cdot18A=108A$.

We chose $h_{RC}$ to bound $p$ on every child of $X_R\times Y_C$. Thus the same $H$ works however we cut the pattern.

We next bound the row sum for a new part $r$ of $R$ in a way that does not depend on where we cut the columns. Divide $H_{RC}$ equally among the points of each occupied cell $R\times C$, giving each point $x$ in this cell mass
\[
 \mu(x)=\frac{H_{RC}}{t_{RC}}=\frac{h_{RC}}{\sqrt{t_{RC}}}.
\]
Write $\mu(U)$ for the total mass of the points in a set $U$ of rows, columns or positions. Thus $\mu(R)=\sum_C H_{RC}\le M$ and $\mu(C)=\sum_R H_{RC}\le M$.

Let $c$ be a new part of $C$, and let $t_{rc}$ count the points in $r\times c$. The assigned host rectangle $I_r\times J_c$ is a child of $X_R\times Y_C$, so $W'_{rc}=\sqrt{t_{rc}}\,p(I_r\times J_c)\le\sqrt{t_{rc}}\,h_{RC}$. Each point $x$ of $r\times c$ satisfies $H_{RC}\mu(x)=h_{RC}^2$. Summing over these points gives
\[
 (W'_{rc})^2\le t_{rc}h_{RC}^2=H_{RC}\mu(r\times c),
\]
also when $r\times c$ contains no points of $P$ since both sides are then zero.

For each new column interval $c$, write $C(c)$ for the old interval containing it. We sum $W'_{rc}\le\sqrt{H_{R,C(c)}}\sqrt{\mu(r\times c)}$ over $c$. By Cauchy--Schwarz,
\[
 \left(\sum_c W'_{rc}\right)^2
 \le \left(\sum_c H_{R,C(c)}\right)\left(\sum_c\mu(r\times c)\right)
 \le bM\mu(r).
\]
Indeed, each $C$ has at most $b$ parts, so the first factor is at most $b\sum_C H_{RC}\le bM$. The second equals $\mu(r)$ since the cells $r\times c$ partition the points in rows $r$.

Thus if $\mu(r)\le4M/b$, the row sum is at most $\sqrt{bM\cdot4M/b}=2M=216A$. We need no mass bound for a singleton $r$. The only point in this row lies in some $R\times C$, so the only nonzero weight in its row is at most $h_{RC}\le H_{RC}\le M$. The same argument applies to columns.

It remains to cut each interval $S$ of $P$ so that every nonsingleton part $s$ satisfies
\[
 \frac{|s|}{|S|}\le\frac4b \qquad\text{and}\qquad
 \frac{\mu(s)}M\le\frac4b.
\]
We will bound the sum of the two left sides by $4/b$. List the $|S|$ points in row order if $S$ is a row interval and in column order otherwise. Starting at zero, give the points consecutive segments as in Figure~\ref{map}, with point $x$ receiving length $1/|S|+\mu(x)/M$. The total length is $1+\mu(S)/M\le2$.

Divide $[0,2)$ into $b$ equal intervals, closed on the left and open on the right. Group the rows or columns of $S$ according to which interval contains the midpoint of the corresponding segment. Since the midpoints occur in order, each nonempty group forms a consecutive part of $S$. Assign the group for the $j$th interval to the $j$th child of the chosen host subinterval, leaving the child unused if the group is empty.

For a nonsingleton part $s$, the distance from the first midpoint to the last includes half of each end segment and all intervening segments. Thus it is at least half the total segment length for $s$. Both midpoints lie in the same interval of length $2/b$, so $|s|/|S|+\mu(s)/M<4/b$, as desired.
\end{proof}

In Figure~\ref{map}, $|R|=8$, so the row segments have lengths $9/32$ for points in $C_1$ and $5/32$ for points in $C_2$. The first four lengths are $9/32,5/32,5/32,9/32$, respectively. Thus the midpoint for row 3 is $9/32+5/32+5/64=33/64$ and that for row 4 is $9/32+5/32+5/32+9/64=47/64$. Both midpoints lie in $[1/2,3/4)$, so these rows use the third child of $X_R$ even though their points lie in different column intervals.

The fourth child of $X_R$ is unused since no midpoint lies in $[3/4,1)$.

For the columns we start again at zero in each interval. The segments in $C_2$ have length $1/4+1/32=9/32$, so column 6, the second in $C_2$, has midpoint $27/64$ in $[1/4,1/2)$. Thus the rectangle for the point $(3,6)$ is the product of the third child of $X_R$ and the second child of $Y_{C_2}$.

\section{Proof of Theorem~\ref{main}}\label{end}

Let $k$ be sufficiently large. We will apply Lemma~\ref{step} $D$ times, starting with one interval on each axis of $P$. We first determine how large the host must be and how many zeros we can allow.

Each step divides each host interval length by $b^j$ for some $1\le j\le T=\lceil2b^2\log(2/\eta)\rceil$. Thus we take $u=b^{DT}$. After $i$ steps each host interval has length $u/b^a$ for some $a\le iT$. If $i<D$, then $DT-a\ge(D-i)T\ge T$, so $b^T$ divides this length, as required for the next step.

If two rows are still together after $D$ steps, their part was a nonsingleton at every step. By Lemma~\ref{step} its size is at most $k(4/b)^D$. Thus $(b/4)^D\ge k$ forces singletons on both axes.

Take any $u\times u$ host with at most $\eta u^2$ zeros. The initial weight is at most $2\eta\sqrt{k}$ and each step multiplies the bound on the row and column sums by $216$. Thus to end with singletons and sums less than one it suffices to have
\[
 D\log(b/4)\ge\log k \qquad\text{and}\qquad 216^D\cdot2\eta\sqrt{k}<1.
\]
By Section~\ref{choices} we want to keep $(\log u)^2/\eta$ small. The second inequality requires $1/\eta>2\sqrt{k}\cdot216^D$, while $\log u=DT\log b$ grows at least as fast as $b^2$ by our choice of $T$. Thus we want to satisfy $D\log(b/4)\ge\log k$ with both $D$ and $\log(b/4)$ small. We take both of order $x=\sqrt{\log k}$. Put
\[
 D=\lceil x\rceil,\qquad b=4\lceil e^x\rceil,\qquad
 \eta=\frac1{4\sqrt{k}\cdot216^D}.
\]
Then $D\log(b/4)\ge x^2=\log k$ and $216^D\cdot2\eta\sqrt{k}=1/2$.

After $D$ steps each occupied cell contains one point. Its weight is just $p$ on the assigned host rectangle and is at most its row sum since all weights are nonnegative. Thus $p\le1/2$ there and at most half the entries are zeros. Choose a one in each of these rectangles. The chosen ones give a copy of $P$ since the assigned intervals are disjoint and in order on each axis.

We have proved $\ex(u,P)<(1-\eta)u^2$, and $1/u<1-\eta<1$ since $u\ge2$ and $0<\eta\le1/4$. It remains to estimate $(\log u)^2/\eta$. Since $D=O(x)$ and $b\le8e^x$,
\[
 \log(2/\eta)=\log8+\tfrac12\log k+D\log216=O(x^2),\qquad
 T=O(e^{2x}x^2).
\]
Thus $\log u=DT\log b=O(e^{2x}x^4)=\exp(O(x))$ and $1/\eta=4\sqrt{k}\cdot216^D=\sqrt{k}\exp(O(x))$. By \eqref{transfer} with $q=1-\eta$ we get
\[
 \log c(P)=O\left(\frac{(\log u)^2}{\eta}\right)
 \le\sqrt{k}\exp(O(x)).
\]
Since $\log L(P)\le\log 2.88+2\log c(P)$ by \eqref{comparison}, this proves Theorem~\ref{main}. \hfill$\square$

\section{Counting permutations with small limits}\label{blocks}

\begin{proof}[Proof of Theorem~\ref{count}]
Fix $k\ge2$ and $t\ge1$. We first count the permutation matrices $P$ of order $k$ for which at least one of $\log c(P)$ and $\log L(P)$ is at most $t$. In either case $\log c(P)=O(t)$ since $\log c(P)\le(9/2)\log L(P)+O(1)$ by \eqref{comparison}. Thus $d(P)\le Ct$ for an absolute constant $C\ge1$ by Lemma~\ref{lowerd}.

In every $j\times j$ grid with $z$ occupied cells we have
\[
 \frac{z}{2j}\le d(P)\le Ct.
\]
Put $D=\lceil 2Ct\rceil$, so that $z\le Dj$. Since $D\le(2C+1)t$, it suffices to bound the number of these permutations by $(B'D^2)^k$ for an absolute constant $B'\ge1$. We may assume $D\le k$, since otherwise $k!\le D^k$.

We want a grid with $O(k)$ occupied cells and $O(D^2)$ positions in each cell. For this we divide each axis into $m=\lceil k/D\rceil$ intervals of length $D$ except possibly the last. Indeed, there are at most $Dm\le k+D\le2k$ occupied cells, each with at most $D^2$ positions. We first count the possible sets of occupied cells and then choose the $k$ positions of the ones within these cells.

To count the sets we use the block contraction argument of Klazar \cite{Klazar} and Cibulka \cite{C}, as in Omar \cite{Omar}. The key is that $z\le Dj$ holds also for every coarser square grid.

We claim that for any fixed $j\times j$ interval grid there are at most $2^{16Dj}$ possible sets of occupied cells as $P$ varies over the permutations we are counting. We use induction on $j$. For $j<4$ there are at most $2^{j^2}$ sets, and $j^2\le16Dj$.

For $j\ge4$, group consecutive grid rows in fours, with a possibly shorter last group, and do the same for columns. This gives another interval grid with $\ell=\lceil j/4\rceil\le j/2$ intervals on each axis. Since our bound on the number of occupied cells holds for every square grid, at most $D\ell$ cells of this coarser grid are occupied. By induction there are at most $2^{16D\ell}$ choices for the set of these cells.

Fix one such set. Each occupied cell of the coarser grid contains at most 16 original cells, so 16 bits suffice to specify which of them are occupied. An empty cell needs no bits. Thus each fixed set of occupied cells in the coarser grid gives at most $2^{16D\ell}$ possible sets in the original grid. Multiplying the two bounds gives at most $2^{32D\ell}\le2^{16Dj}$. This proves the claim.

Taking $j=m$ gives at most $2^{16Dm}\le2^{32k}$ sets of occupied cells. For each set, the ones of $P$ lie among at most $2kD^2$ positions. Counting all $k$-element subsets of these positions, even those with two in the same row or column, gives at most
\[
 2^{32k}\binom{2kD^2}{k}
 \le 2^{32k}\frac{(2kD^2)^k}{k!}\le (2^{32}\cdot2eD^2)^k
\]
permutations in total, since $k!\ge(k/e)^k$. This proves the first assertion.

Now fix $0<\alpha<1/2$ and let $N_k$ count the permutations for which \emph{both} logarithms are at most $k^\alpha$. These permutations also satisfy the condition in the first assertion with $t=k^\alpha$, so
\[
 N_k\le (Bk^{2\alpha})^k=(k!)^{2\alpha+o(1)}
\]
by Stirling's formula $\log(k!)=k\log k+O(k)$.

For the lower bound we want to permute points independently within blocks. We first explain how to join the blocks so that we can bound $c(P)$ in terms of the limits of the individual blocks.

Suppose permutation matrices $A$ and $B$ of orders $a,b\ge2$ have ones in their bottom right and top left corners, respectively. Place them along the diagonal so that just these two entries coincide and put zeros elsewhere. The common row and column have no other ones, so the resulting matrix $Q$ is a permutation matrix of order $a+b-1$. Keszegh \cite[Theorem~2.2]{Kesz} proved that $\ex(n,Q)\le\ex(n,A)+\ex(n,B)$. Dividing by $n$ and taking limits gives $c(Q)\le c(A)+c(B)$.

Thus if we join at most $k$ blocks in this way, $\log c(P)$ is at most $\log k$ plus the largest logarithm of a block limit. For blocks of order $k^{\beta+o(1)}$ with fixed $\beta>0$, Theorem~\ref{main} bounds the latter by $k^{\beta/2+o(1)}$ since $\exp(K\sqrt{\log k})=k^{o(1)}$. With $r$ interior rows in a block we have $r!$ choices, so the contribution per interior row to the logarithm of the count is $\log(r!)/r=\log r+O(1)$. For $r$ of order $k^\beta$ this is $\beta\log k+O(1)$. Thus we want $\beta$ as large as possible subject to $\beta/2<\alpha$.

Fix $0<\beta<2\alpha$ and put $m=\lfloor k^\beta\rfloor$. For sufficiently large $k$ we have $m\ge2$. If we count the top left corner first, each block of order $m+1$ adds $m$ rows and $m$ columns. Thus we write $k-1=qm+s$ with $0\le s<m$. Take $q$ blocks of order $m+1$, each with ones in the top left and bottom right corners. Join them as above and, if $s>0$, join an identity matrix of order $s+1$ at the end. Each join leaves the bottom right corner available for the next block. The resulting permutation matrix has order $1+qm+s=k$.

In each block of order $m+1$ the two corner ones leave $m-1$ interior rows and $m-1$ interior columns. We may put any permutation matrix on these rows and columns. These choices are independent and we can recover them by restricting to the interiors. Thus we get $((m-1)!)^q$ distinct permutation matrices $P$.

Recall that $C_{m+1}$ is the maximum of $c$ over patterns of order $m+1$. Every block has F\"uredi--Hajnal limit at most $C_{m+1}$. This holds also for the smaller identity since we can extend it by diagonal points to order $m+1$, and every matrix avoiding it avoids its extension. There are at most $q+1\le k$ blocks counting the possible identity. Repeated application of Keszegh's inequality gives $c(P)\le(q+1)C_{m+1}\le kC_{m+1}$. Hence
\[
 \log c(P)\le\log k+\log C_{m+1}\le k^{\beta/2+o(1)}.
\]
Since $\log L(P)\le\log 2.88+2\log c(P)$, the same bound holds for $\log L(P)$. As $\beta/2<\alpha$, all these permutations contribute to $N_k$ for sufficiently large $k$.

The total number of interior rows in the full blocks is $q(m-1)=k-1-s-q=k-o(k)$ since $s<m=o(k)$ and $q\le k/m=o(k)$. Also $\log(m-1)=\beta\log k+o(1)$. Thus by Stirling's formula
\[
 \log N_k\ge q\log((m-1)!)=q(m-1)(\log(m-1)+O(1))
 =(\beta+o(1))\log(k!).
\]
Thus
\[
 \beta\le\liminf_{k\to\infty}\frac{\log N_k}{\log(k!)}
 \le\limsup_{k\to\infty}\frac{\log N_k}{\log(k!)}\le 2\alpha,
\]
where the last inequality follows from the upper bound on $N_k$. Since we may take any fixed $\beta$ between $0$ and $2\alpha$, the limit is $2\alpha$.
\end{proof}

\section{A family of permutations with large limits}\label{scatter}

Return to the example in Section~\ref{lower} with $k=2n$, $n\ge3$ and $\pi$ fixing every odd position. The even positions must then contain the even values. Define $\sigma(i)=\pi(2i)/2$ for $i\in[n]$, and let $Q$ be the permutation matrix of $\sigma$. We can obtain $Q$ from $P$ by selecting its even rows and columns. Thus any copy of $P$ contains a copy of $Q$. Every matrix or permutation avoiding $Q$ also avoids $P$, so $c(P)\ge c(Q)$ and $L(P)\ge L(Q)$.

Let $D$ be the largest multiplicity of a difference vector
\[
 (i-j,\sigma(i)-\sigma(j)),\qquad i,j\in[n],\quad i\ne j.
\]
Thus we count ordered pairs of distinct points of $Q$. Cibulka and Kyn\v cl \cite[Sections~1 and~9.1]{CK} call $Q$ \emph{scattered} if $D<4\log_2 n/\log_2\log_2 n$. They singled out the case of scattered $Q$ as one in which they had no subexponential upper bound for $c(P)$. Theorem~\ref{main} gives such a bound for every $P$. We show that both $\log c(P)$ and $\log L(P)$ are $k^{1/2+o(1)}$ whenever $D=n^{o(1)}$, which includes the scattered case since $4\log_2 n/\log_2\log_2 n=n^{o(1)}$.

We will find a grid of $Q$ with at least $n/2$ occupied cells. For this to give a large lower bound on $d(Q)$, we want few intervals on each axis. For an integer $1\le s\le n$, divide each axis into intervals of length $s$ except possibly the last. Set aside the first point in row order in each occupied cell. If $z$ cells are occupied, this leaves $n-z$ points in all. Pair each of these $n-z$ points with the point set aside in its cell, in that order. These ordered pairs are distinct since their first points are distinct. Their difference vectors need not be distinct, which is where we use the bound $D$.

The points of each pair are in the same cell, so each coordinate of their difference has absolute value at most $s-1$. The bound is independent of the location of the cell, so all $n-z$ differences lie in the same box $[-s,s]^2$. It contains $(2s+1)^2\le9s^2$ integer vectors. Each occurs at most $D$ times, so $n-z\le9Ds^2$. Thus $z\ge n/2$ whenever $18Ds^2\le n$.

Since $D=n^{o(1)}$, we have $n/D\to\infty$. Thus for sufficiently large $n$ we can take the largest positive integer $s$ satisfying $18Ds^2\le n$, namely $s=\lfloor\sqrt{n/(18D)}\rfloor$. The quantity inside the floor tends to infinity, so $s\sim\sqrt{n/(18D)}$. There are $j=\lceil n/s\rceil\le2n/s$ intervals on each axis. Consequently
\[
 d(Q)\ge\frac{z}{2j}\ge\frac{n}{4j}\ge\frac{s}{8}=\Omega\bigl(\sqrt{n/D}\bigr).
\]
Since $n/D\to\infty$, Lemma~\ref{lowerd} and the comparison just after it imply that both logarithms for $Q$ are $\Omega(\sqrt{n/D})$. The same holds for $P$ by the containment above. Since $k=2n$ and $D=n^{o(1)}$, we have $\sqrt{n/D}=k^{1/2+o(1)}$, giving the claimed exponent together with Theorem~\ref{main}.

It would be interesting to determine whether $\log C_k=\Theta(\sqrt{k})$. By \eqref{comparison}, this is equivalent to asking whether $\log S_k=\Theta(\sqrt{k})$.

\subsection*{Formalization in Lean}

We have formalized the proofs of Theorems~\ref{main} and~\ref{count} in Lean~\cite{Lean}, including the existence of both limits. We use the same dyadic construction, subdivision of the host and pattern, and count of occupied cells. For the results we cite on rounding and on passing from one matrix size to all sizes, we prove bounds sufficient for our applications.

For the first inequality in \eqref{comparison}, the proof in Lean gives the sufficient bound $L(P)\le 2^{64}c(P)^2$. In place of the second inequality, it obtains a lower bound on $L(P)$ directly from the matrix avoiding $P$ in the proof of Lemma~\ref{lowerd}. To see how, fix an integer $h\ge2$ such that $d(P)>2048h$. Put $N=2^{6h}$ and $m=2^{5h-2}$. The avoiding matrix constructed for this $h$ has at least $N^2/2^h=4mN$ ones. At least $m$ rows have at least $2m$ ones each, since otherwise these rows contribute fewer than $mN$ ones and the other rows contribute at most $2mN$.

Fix $m$ such rows and choose a one in each in order, using distinct columns. At most $m-1$ columns have been used at any step, so there are at least $m^m$ choices in all. The relative order of the chosen columns gives a permutation avoiding $P$, since any copy of $P$ among the chosen ones would also be a copy in the original matrix. Given the permutation and the set of chosen columns, we can recover every chosen one. If the $i$th value of the permutation is $j$, the $i$th chosen row uses the $j$th smallest chosen column. Thus each permutation occurs at most $\binom Nm$ times.

Since at most $L(P)^m$ permutations of length $m$ avoid $P$, taking $m$th roots and using $\binom Nm\le(3N/m)^m$ gives
\[
 L(P)\ge\left(\frac{m^m}{\binom Nm}\right)^{1/m}
 \ge\frac{m^2}{3N}=\frac{2^{4h-4}}3\ge2^h.
\]

\section*{Use of AI-assisted tools}

I used Codex to assist with exploring and developing proofs, searching the literature, writing and checking Lean code, and preparing the manuscript.

\end{document}